\documentclass[11pt]{article}
\usepackage[T1]{fontenc}
\usepackage{lmodern}
\usepackage[margin=1in]{geometry}
\usepackage{amsmath,amssymb,amsthm,mathtools}
\usepackage{booktabs,array}
\usepackage[section]{placeins}
\usepackage{needspace,microtype}
\usepackage[hidelinks]{hyperref}
\hypersetup{pdftitle={Counting sextic S4-fields of type 6T7},pdfsubject={Asymptotic counting of sextic S4-fields of type 6T7}}
\newtheorem{theorem}{Theorem}[section]
\newtheorem{proposition}[theorem]{Proposition}
\newtheorem{lemma}[theorem]{Lemma}
\newtheorem{corollary}[theorem]{Corollary}
\theoremstyle{remark}

\allowdisplaybreaks[1]
\title{Counting sextic $S_4$-fields of type $6T7$}
\author{Haoyang Yuan}
\date{}
\begin{document}
\maketitle
\begin{abstract}
Let $N_6(X)$ be the number of  sextic $S_4$-fields of type 6t7 and of absolute discriminant at most $X$. For some $\eta_6>0$ we prove
\begin{gather*}
 N_6(X)=C_6X^{1/2}\log X+c_6X^{1/2}
       +O(X^{1/2-\eta_6}),\\
 C_6=\frac{45}{512}\prod_{p>2}(1-p^{-2}-2p^{-3}+2p^{-4}).
\end{gather*}
Let $F$ be the cubic resolvent of a quartic $S_4$-field $K$ and
$f(K)$ the index of its cubic resolvent order in $\mathcal O_F$.
The associated sextic field has absolute discriminant
$(|\operatorname{Disc}(F)|f(K))^2$. Counting by $F$ and by $f(K)$
gives the mean residue of the fixed-resolvent series and an absolutely
convergent expression for $c_6$.
\end{abstract}

\section{Introduction}\label{sec:introduction}
Write $D_E=|\operatorname{Disc}(E)|$ for the absolute discriminant
of a number field $E$. In the action $6T7$, $S_4$ permutes the six
two-element subsets of $\{1,2,3,4\}$. Let $N_6(X)$ count
$\mathbb Q$-isomorphism classes of sextic fields $T$ with $D_T\le X$
for which the Galois action on the embeddings has type $6T7$.

\begin{theorem}\label{thm:main}
There exist constants $c_6\in\mathbb R$ and $\eta_6>0$ such that
\[
 N_6(X)=C_6X^{1/2}\log X+c_6X^{1/2}
           +O(X^{1/2-\eta_6}),
\]
where
\[
 C_6=\frac{45}{512}\prod_{p>2}
          (1-p^{-2}-2p^{-3}+2p^{-4})
    =\frac{45}{64\pi^2}\prod_{p>2}
          \left(1-\frac{2}{p^2(p+1)}\right)>0.
\]
\end{theorem}

The index of a permutation on six points is six minus its number of cycles,
including fixed points. In the edge action the minimum positive index is two,
attained by the two rational classes of transpositions and double transpositions.
Malle's conjecture thus predicts the order $X^{1/2}\log X$ \cite{Mal04}.
Since transpositions generate $S_4$, the action is non-concentrated in the
sense of Alberts, Lemke Oliver, Wang, and Wood. They obtain an asymptotic
for the concentrated action $6T8$ and record the bounds
$X^{1/2}\ll N_6(X)\ll_\epsilon X^{1/2+\epsilon}$ for $6T7$
\cite[Theorem 1.11 and Section 7.2]{ALWW}. Shankar and Varma \cite{SV}
give an asymptotic with a local-mass constant for Galois octic
$D_4$-fields, another non-concentrated family.

Let $K$ be a quartic field whose normal closure $M$ has Galois group $S_4$.
The non-Galois cubic resolvent $F$ is the fixed field of the stabilizer
of a partition of the four embeddings into two pairs. The stabilizer
of either pair has fixed field $T$, a quadratic extension of $F$.
Let $f(K)=[\mathcal O_F:R_K]$ be the index of the cubic resolvent
order $R_K$ of $\mathcal O_K$. Proposition~\ref{prop:algebra} gives
\[
 D_K=D_Ff(K)^2,\qquad D_T=(D_Ff(K))^2.
\]
The action on pairings gives $S_4/V_4\simeq S_3$, where $V_4$ consists
of the identity and the double transpositions. At a tame prime $p$,
transposition inertia gives $(v_p(D_F),v_p(f(K)))=(1,0)$ and double
transposition inertia gives $(0,1)$. Each contributes $p^2$ to $D_T$.
With $Y=X^{1/2}$ the discriminant bound becomes $D_F f(K)\le Y$.

Write $a_F(m)$ for the number of quartic $S_4$-fields with resolvent
$F$ and index $f(K)=m$. Its two partial sums are
\[
 A_F(Z)=\sum_{m\le Z}a_F(m),\qquad C_m(H)=\sum_{D_F\le H}a_F(m).
\]
For fixed $F$, the series $\Phi_F(s)$ of Cohen and Thorne \cite{CT}
gives $A_F(Z)\sim r_F Z$, with $r_F$ its residue at one.
At $Z=Y/D_F$ the main terms for $D_F\le H$ sum to $Y\sum_{D_F\le H}r_F/D_F$.

For $Z=H^b$ with $b>0$ fixed and sufficiently small, counting the
fields in the rectangle $D_F\le H$, $f(K)\le Z$ gives
\[
 \frac{1}{HZ}\sum_{D_F\le H} A_F(Z)
     =\frac{1}{HZ}\sum_{m\le Z} C_m(H).
\]
The zero-density estimate of Lemke Oliver, Thorner, and Zaman
\cite{LTZ}, together with convexity for the exceptional resolvents,
gives $H^{-1}\sum_{D_F\le H}r_F$ on the left up to a power-saving
error. The uniform fixed-index count gives $2C_6$ on the right
with the same precision. Thus, for some $c>0$,
\[
 \sum_{D_F\le H}r_F=2C_6H+O(H^{1-c})
\]
and partial summation gives the logarithmic and constant terms in
$\sum_{D_F\le H} r_F/D_F$. The constant enters \eqref{eq:secondary-constant}.
Split the region $D_Ff(K)\le Y$ at $U=Y^{1-b}$. For $D_F\le U$
we use the residue sum, and for $D_F>U$ the bound $f(K)<Y/U$ lets us
sum by index. The same estimates give limiting proportion $t$ for
$D_F\le X^{t/2}$ when $0<t<1$ is fixed (Corollary~\ref{cor:loguniform}).

Throughout, number fields are counted up to $\mathbb Q$-isomorphism,
and sums over $F$ run over non-Galois cubic fields.

\section{Resolvents and fixed-resolvent series}\label{sec:resolvents}

\begin{proposition}\label{prop:algebra}
Quartic $S_4$-fields $K$ and sextic $6T7$-fields $T$ are in bijection
up to $\mathbb Q$-isomorphism. In their common normal closure let
$F=\operatorname{Res}(K)$ be the cubic resolvent. If $R_K$ is the
cubic resolvent order of $\mathcal O_K$ and $f(K)=[\mathcal O_F:R_K]$,
then $D_K=D_F f(K)^2$ and $D_T=(D_F f(K))^2$. Set
\[
 a_F(m)=\#\{K:\operatorname{Res}(K)\simeq F,\ f(K)=m\},
 \qquad A_F(x)=\sum_{m\le x}a_F(m).
\]
Then, for $Y\ge1$,
\[
 N_6(Y^2)=\sum_{F}\sum_{D_Fm\le Y}a_F(m)
         =\sum_{D_F\le Y}A_F(Y/D_F),
\]
where $F$ ranges over non-Galois cubic fields.
\end{proposition}
\begin{proof}
In an $S_4$-Galois extension $M/\mathbb Q$, the letter and edge
stabilizers are conjugate to $H_4=\operatorname{Stab}(1)$ and
$H_6=\langle(12),(34)\rangle$, respectively. Both actions are
faithful and every automorphism of $S_4$ is inner. Thus $M$ determines
the isomorphism classes of $K=M^{H_4}$ and $T=M^{H_6}$, and each
recovers $M$ as its normal closure. The stabilizer $H_3$ of
$\{\{1,2\},\{3,4\}\}$ permutes its two edges transitively, so
$[H_3:H_6]=2$. The action on pairings has kernel $V_4$ and gives the
cubic resolvent $F=M^{H_3}\subset T$.

Let $\chi_4,\chi_3,\chi_6$ be the permutation characters on letters,
pairings, and edges. The even functions under edge complementation
afford $\chi_3$. For $\sum_i x_i=0$, set $u_{ij}=x_i+x_j$. Then
\[
 u_{ij}=-u_{kl}\quad(\{i,j,k,l\}=\{1,2,3,4\}),\qquad
 \sum_{j\ne i}u_{ij}=2x_i.
\]
Thus $x\mapsto u$ identifies the standard representation with the
three-dimensional space of odd functions. Taking Artin conductors in
$\chi_6-\chi_3=\chi_4-1$ gives $D_T=D_KD_F$. The unique cubic
resolvent order $R_K$ has discriminant $\operatorname{Disc}(K)$
\cite[Definition 8 and Corollary 5]{Bha04}, whence
\[
 D_K=D_F[\mathcal O_F:R_K]^2,\qquad
 D_T=D_F^2 f(K)^2.
\]
Grouping the fields with $D_F f(K)\le Y$ by $F$ gives the count.
\end{proof}

Let $r_2(F)$ be the number of complex places and
$h_2(F)=|\operatorname{Cl}(F)[2]|$. A nontrivial quadratic character
$\psi$ of the ray class group $\operatorname{Cl}_{(4)}(F)$ of finite
modulus $4\mathcal O_F$ cuts out an extension $F(\sqrt\alpha)/F$
split at the real places, with relative discriminant dividing $(4)$.
We may take $\alpha$ totally positive with $(\alpha)=\mathfrak a^2$, so
$N_{F/\mathbb Q}\alpha=(N\mathfrak a)^2$ \cite[Lemma 3.6]{CT}.
The resolvent correspondence assigns to $\psi$ a quartic $S_4$-field $L$,
distinct for distinct $\psi$ since $\operatorname{Aut}(F)=1$. These $L$
form Cohen and Thorne's set $\mathcal L_2(F)$
\cite[Definition 1.2, Theorem 2.2 and Proposition 6.4(2)]{CT}.
Thus $L$ is totally real if $F$ is, $f(L)\in\{1,2,4,8\}$, and $2$
is totally ramified in $L$ when $f(L)=8$. Write $T_L=F(\sqrt\alpha)$
and $\psi_L=\psi$ for the corresponding extension and character.

For the edge field $T=F(\sqrt\beta)$ of $L$, the relative basis
$(1,\sqrt\beta)$ gives
\[
 \operatorname{Disc}(T)\equiv\operatorname{Disc}(F)^2 N_{F/\mathbb Q}(4\beta)
 \equiv N_{F/\mathbb Q}\beta\pmod{\mathbb Q^{\times2}}.
\]
Transpositions act evenly on the edges, so this norm is a square.
Uniqueness in \cite[Theorem 2.2]{CT} identifies $T$ with $T_L$ over $F$.
By Proposition~\ref{prop:algebra} and the tower discriminant formula,
\[
  D_L=D_{T_L}/D_F=D_F N\mathfrak d(T_L/F),\qquad D_F\le D_L\le64D_F.
\]
Here $N(4\mathcal O_F)=64$. The kernel of
$\operatorname{Cl}_{(4)}(F)\to\operatorname{Cl}(F)$ is a quotient of
$(\mathcal O_F/4\mathcal O_F)^\times$. Counting quadratic characters gives
\[
 1+|\mathcal L_2(F)|
   =|\operatorname{Cl}_{(4)}(F)/\operatorname{Cl}_{(4)}(F)^2|
   \le64h_2(F).
\]

For each prime $p$, let $\mathcal I_p$ consist of the squarefree
integral ideals of $F$ of norm $p^2$. For $p>2$ define
\[
 g_F(p)=|\mathcal I_p|,\qquad
 \omega_L(p)=\sum_{\mathfrak b\in\mathcal I_p}
                    \psi_L\bigl(\mathfrak b/(p)\bigr).
\]
For the cubic splitting types $(111),(21),(3),(1^21),(1^3)$ the
values of $g_F(p)$ are $3,1,0,1,0$, respectively. Each digit gives
a residue degree and its superscript the ramification index.

Write $E_p=E\otimes_{\mathbb Q}\mathbb Q_p$ for the full local algebra
of a number field $E$. For a cubic \'etale $\mathbb Q_2$-algebra $A$,
Table~\ref{tab:M1} gives the local mass polynomial $M_A(z)$ of
Lemma~\ref{lem:locallifts}. At $z=2^{-s}$, $M_{F_2}(z)$ is the factor
$M_1(s)$ of \cite[Theorem 1.4]{CT}. We use the same polynomial variable
for their auxiliary factor $M_{2,L}$.

\begin{proposition}\label{prop:CT}
For $\operatorname{Re}s>1$, the principal term and the full series are
\begin{align*}
 P_F(s)&=2^{-r_2(F)}M_{F_2}(2^{-s})\prod_{p>2}(1+g_F(p)p^{-s}),\\
 \Phi_F(s)&:=1+\sum_{m\ge1}a_F(m)m^{-s}\\
 &=P_F(s)+2^{-r_2(F)}\sum_{L\in\mathcal L_2(F)}
           M_{2,L}(2^{-s})\prod_{p>2}(1+\omega_L(p)p^{-s}).
\end{align*}
Each $M_{2,L}$ has degree at most four, constant term one, and
uniformly bounded coefficient $\ell^1$-norm. Moreover,
\[
 1+|\mathcal L_2(F)|\le64h_2(F),\qquad D_F\le D_L\le64D_F,\qquad
 |\omega_L(p)|\le g_F(p)\quad(p>2).
\]
\end{proposition}
\begin{proof}
Cohen and Thorne \cite[Definition 3.1, Theorem 3.2 and (3.1)]{CT}
sum over $\mathfrak c\mid(2)$ and characters $\chi$ of
$C_{\mathfrak c^2}$, their quotient of the square-norm ideals prime
to $\mathfrak c$. The additive constant in \cite[Definition 1.1]{CT}
is $1$ for non-Galois $F$. Pull $\chi$ back to a ray class character $\psi$ along
\[
 \operatorname{Cl}_{(4)}(F)/\operatorname{Cl}_{(4)}(F)^2
 \xrightarrow{\ \sim\ } C_{(4)}\twoheadrightarrow C_{\mathfrak c^2}.
\]
The inverse isomorphism sends $[\mathfrak b]$ to
$[\mathfrak b/(\sqrt{N\mathfrak b})]$ \cite[Proposition 4.1(1) and proof of (3)]{CT}.
For $p>2$ the Euler coefficient is therefore
\[
 \sum_{\mathfrak b\in\mathcal I_p}\chi(\mathfrak b)
 =\sum_{\mathfrak b\in\mathcal I_p}\psi(\mathfrak b/(p))
 =\begin{cases}g_F(p),&\psi=1,\\
                \omega_L(p),&\psi\leftrightarrow L.\end{cases}
\]
In particular $|\omega_L(p)|\le g_F(p)$.

For fixed $\psi$, sum over those $\mathfrak c$ for which $\psi$
descends to a character $\chi_{\mathfrak c}$ of $C_{\mathfrak c^2}$.
Write $d_{\mathfrak c}=\log_2 N\mathfrak c$, let
$f_{\mathfrak p}$ be the residue degree, and set
$u_{\mathfrak c}=\sum_{\mathfrak b\in\mathcal I_2}
\chi_{\mathfrak c}(\mathfrak b)$, extending the character by zero
on ideals not coprime to $\mathfrak c$. After extracting
$2^{-r_2(F)}$, the factor at $2$ is the polynomial
\[
 \sum_{\mathfrak c}
 \frac{4z_F(\mathfrak c)}{N\mathfrak c}\,
 z^{3-d_{\mathfrak c}}(1+u_{\mathfrak c}z)
 \prod_{\mathfrak p\mid\mathfrak c}(1-z^{f_{\mathfrak p}}),
 \qquad z=2^{-s},
\]
where $z_F(\mathfrak c)\in\{1,2\}$ is given in \cite[Definition 3.1]{CT}.
The degree is at most $3-d_{\mathfrak c}+1+\sum_{\mathfrak p\mid\mathfrak c}
f_{\mathfrak p}\le4$. Since $|u_{\mathfrak c}|\le3$ and
$\prod_{\mathfrak p\mid\mathfrak c}2\le N\mathfrak c$, each summand has
coefficient $\ell^1$-norm at most $32$. There are at most eight summands.
Only $\mathfrak c=(2)$ contributes to the constant term, with
$4z_F((2))/8=1$ for every $\psi$.

For $\psi=1$, $u_{\mathfrak c}$ counts the ideals of $\mathcal I_2$
coprime to $\mathfrak c$. Substitution gives $M_{F_2}$ in
Table~\ref{tab:M1}. In particular, for $(2)=\mathfrak p^2\mathfrak q$
the six divisors of $(2)$ give
\[
 (1+2z)(1-z)^2+z(1-z)
 +2(1+z_F(\mathfrak q))z^2(1-z)+4z^3(1+z).
\]
Here $z_F(\mathfrak q)=1$ or $2$ as $\operatorname{Disc}(F)\equiv0$
or $4\bmod8$, respectively. For $\psi\leftrightarrow L$ the same
divisor sum gives $M_{2,L}$.
\end{proof}

\subsection{Analytic properties and elementary estimates}
For a degree-$n$ $S_n$-field $E$ ($n=3,4$), write
$\mathbf1\oplus\rho_E$ for the permutation representation on its embeddings.
Thus $\rho_E$ is the standard representation and $\zeta_F(s)=\zeta(s)L(s,\rho_F)$. Write
\[
 P_F(s)=\sum_{m\ge1}p_F(m)m^{-s}.
\]
By Proposition~\ref{prop:CT}, the coefficients $a_F(m)$ and $p_F(m)$
vanish unless $m=2^jn$ with $0\le j\le4$ and $n$ odd and squarefree.
For $x\ge1$ the sum of the coefficients of $\Phi_F$ up to $x$ is $1+A_F(x)$.
We write $\omega(n)$ for the number of distinct prime divisors of $n$
and $\tau_3(n)$ for the number of ordered triples of positive integers
with product $n$.

\begin{lemma}\label{lem:analytic}
The principal series factors as $P_F(s)=\zeta_F(s)G_F(s)$.
For $L\in\mathcal L_2(F)$ the corresponding summand of $\Phi_F-P_F$,
including $2^{-r_2(F)}$, factors as $L(s,\rho_L)G_L(s)$.
Here $L(s,\rho_L)$ is an entire Hecke $L$-function of absolute conductor
$D_L\le64D_F$. For $E=F$ or $E\in\mathcal L_2(F)$, the factor $G_E$
is holomorphic in $\operatorname{Re}s>1/2$ and satisfies
\[
 |G_E(s)|\ll_{\sigma_0,\epsilon}D_F^\epsilon
 \qquad(\operatorname{Re}s\ge\sigma_0>1/2).
\]
In particular,
\[
 r_F:=\operatorname*{Res}_{s=1}\Phi_F(s)
     =\operatorname*{Res}_{s=1}P_F(s)
     =L(1,\rho_F)G_F(1)>0,\qquad r_F\ll_\epsilon D_F^\epsilon.
\]
Uniformly in $F,m,x$, for $x\ge1$,
\[
 0\le p_F(m)\ll\tau_3(m),\qquad
 0\le a_F(m)\ll h_2(F)\tau_3(m),\qquad
 A_F(x)\ll h_2(F)x\log^2(2x).
\]
\end{lemma}
\begin{proof}
By reciprocity $\psi_L$ is the nontrivial character of
$H_3/H_6=\operatorname{Gal}(T_L/F)$. Inducing
$\mathbf1\oplus\psi_L=\operatorname{Ind}_{H_6}^{H_3}\mathbf1$ to $S_4$ gives
\[
 \operatorname{Ind}_{H_3}^{S_4}\psi_L=\chi_6-\chi_3=\chi_4-1.
\]
Hence $L(s,\rho_L)=L_F(s,\psi_L)$, the Hecke $L$-function of the quadratic
extension $T_L/F$. Its absolute conductor is $D_F N\mathfrak d(T_L/F)=D_L$.

For $p\nmid 2D_F$, the map $\mathfrak p\mapsto(p)/\mathfrak p$ identifies
degree-one primes above $p$ with $\mathcal I_p$. The permutation and
induced character formulas give, respectively,
\begin{align*}
 1+\operatorname{tr}\rho_F(\operatorname{Frob}_p)
   &=\#\{\mathfrak p:N\mathfrak p=p\}=g_F(p) &&(p\nmid2D_F),\\
 \operatorname{tr}\rho_L(\operatorname{Frob}_p)
   &=\sum_{N\mathfrak p=p}\psi_L(\mathfrak p)=\omega_L(p) &&(p\nmid2D_L),
\end{align*}
since $\psi_L(\mathfrak p^{-1})=\psi_L(\mathfrak p)$.

For $E=F$ or $L$, take $(W,a_p)=(\mathbf1\oplus\rho_F,g_F(p))$ or
$(\rho_L,\omega_L(p))$, respectively. At an odd prime the quotient
factor, with $t=p^{-s}$ and $I_p$ the inertia group, is
\[
 (1+a_pt)\det(1-t\operatorname{Frob}_p\mid W^{I_p})
 =1+\bigl(a_p-\operatorname{tr}(\operatorname{Frob}_p\mid W^{I_p})\bigr)t+O(t^2).
\]
Its coefficient $\ell^1$-norm is at most $(1+|a_p|)2^{\dim W}\le32$,
since the Frobenius eigenvalues have modulus one. For $p\nmid2D_E$
the linear term vanishes, so the product over these primes converges
normally in $\operatorname{Re}s>1/2$. The odd ramified factors contribute
$\ll32^{\omega(D_E)}\ll_\epsilon D_F^\epsilon$.
At $2$, Proposition~\ref{prop:CT} bounds the polynomial and the
inverse $L$-factor has degree at most three.

At $s=1$ each odd factor of $G_F$ equals
$(1+g_F(p)/p)\prod_{\mathfrak p\mid p}(1-(N\mathfrak p)^{-1})>0$.
The dyadic factor is positive by Table~\ref{tab:M1}, so absolute convergence
gives $G_F(1)>0$. The auxiliary summands are holomorphic there.
Since $\rho_F$ is induced from an order-three character over the quadratic
resolvent and has conductor $D_F$, convexity gives
\[
 \operatorname*{Res}_{s=1}\zeta_F(s)=L(1,\rho_F)\ll_\epsilon D_F^\epsilon,
 \qquad r_F=L(1,\rho_F)G_F(1)>0.
\]

For $m=2^jn$ in the support, the principal Euler product gives
$0\le p_F(m)\ll3^{\omega(n)}$. Each auxiliary summand has coefficient
$\ll3^{\omega(n)}$ in absolute value, so
\[
 |a_F(m)+\mathbf1_{m=1}-p_F(m)|
   \ll|\mathcal L_2(F)|\,3^{\omega(n)}.
\]
Now $3^{\omega(n)}=\tau_3(n)\le\tau_3(m)$ and
$1+|\mathcal L_2(F)|\ll h_2(F)$. Summing the coefficient bound uses
$\sum_{m\le x}\tau_3(m)\ll x\log^2(2x)$.
\end{proof}

The mean $2$-torsion bound \cite[Theorem 1]{BV} and the cubic field
count \cite[Theorem 1]{BSW} give
\begin{equation}\label{eq:torsion-mean}
 \sum_{D_F\le H}h_2(F)\ll H.
\end{equation}

\begin{proposition}\label{prop:convexfixed}
For every $\epsilon>0$, uniformly for non-Galois cubic fields $F$
and $x\ge1$,
\[
\begin{aligned}
 A_F(x)&=r_Fx+
 O_\epsilon\!\left(h_2(F)D_F^{1/8+\epsilon}x^{3/4+\epsilon}\right),\\
 \sum_{m\le x}p_F(m)&=r_Fx+
 O_\epsilon\!\left(D_F^{1/8+\epsilon}x^{3/4+\epsilon}\right).
\end{aligned}
\]
\end{proposition}
\begin{proof}
Take $(\Psi,w)=(P_F,1)$ or $(\Phi_F,h_2(F))$, and let $c(m)\ge0$
be the coefficients of $\Psi$. By Lemma~\ref{lem:analytic} the only pole
in $\operatorname{Re}s>1/2$ is at $1$, of residue $r_F$. The degree-three factors
have analytic conductor $\ll D_F(1+|t|)^3$ on the strip below.
Convexity gives, for $0<\epsilon<1/8$,
\[
 |\Psi(\sigma+it)|
 \ll_\epsilon w D_F^{1/4+\epsilon}(1+|t|)^{3/4+\epsilon}
 \qquad
 \left(\tfrac12+\epsilon\le\sigma\le1+\epsilon,\ |t|\ge2\right).
\]
This also holds for $|t|\le2$ on $\sigma=1/2+\epsilon$. With the
kernel $x^{s+1}/(s(s+1))$ the horizontal integrals are
$O_{F,x,\epsilon}(|t|^{-5/4+\epsilon})$, so shifting the Riesz
integral from $1+\epsilon$ to $1/2+\epsilon$ gives
\[
 \begin{aligned}
 S(x):=\sum_{m\le x}c(m)(x-m)
 &=\frac{r_Fx^2}{2}
   +\frac{1}{2\pi i}\int_{\operatorname{Re}s=1/2+\epsilon}
         \Psi(s)\frac{x^{s+1}}{s(s+1)}\,ds\\
 &=\frac{r_Fx^2}{2}
   +O_\epsilon\!\left(w D_F^{1/4+\epsilon}x^{3/2+\epsilon}\right).
 \end{aligned}
\]
Set $h=D_F^{1/8}x^{3/4}$, so $D_F^{1/4}x^{3/2}/h=h$.
For $h\le x/2$, positivity gives
\begin{equation}\label{eq:riesz-difference}
 \frac{S(x)-S(x-h)}h
 \le\sum_{m\le x}c(m)
 \le\frac{S(x+h)-S(x)}h.
\end{equation}
Both difference quotients are
\[
 r_Fx+O_\epsilon\!\left(r_Fh+
 w D_F^{1/4+\epsilon}x^{3/2+\epsilon}/h\right)
 =r_Fx+O_\epsilon\!\left(w D_F^{1/8+\epsilon}x^{3/4+\epsilon}\right),
\]
since $r_F\ll_\epsilon D_F^\epsilon$. If $h>x/2$, Lemma~\ref{lem:analytic}
instead gives
\[
 \left|\sum_{m\le x}c(m)-r_Fx\right|
 \ll wx\log^2(2x)+r_Fx\ll_\epsilon w D_F^\epsilon h x^\epsilon .
\]
The two sums are $\sum_{m\le x}p_F(m)$ and $1+A_F(x)$, with $1\le h$.
\end{proof}

\section{Local masses and the mean index coefficients}\label{sec:local}
For a finite \'etale $\mathbb Q_p$-algebra $A$, let $a(A)$ be the
discriminant exponent of its maximal order. For a quartic algebra $B$
the action on the three pairings gives the cubic resolvent $A=\operatorname{Res}(B)$. Then
\[
 j(B)=\tfrac12\bigl(a(B)-a(A)\bigr),\qquad
 j(K_p)=v_p(f(K)).
\]
Local sums run over isomorphism classes, and automorphisms are taken over $\mathbb Q_p$.

\begin{lemma}\label{lem:locallifts}
Let $A/\mathbb Q_p$ be a cubic \'etale algebra with $r$ field
factors, and let $\rho:G_{\mathbb Q_p}\to S_3$ define $A$. The lifts
of $\rho$ to $S_4$ modulo conjugation by the kernel $V_4$ are parametrized by
\[
 \ker\!\left(N_{A/\mathbb Q_p}:A^\times/A^{\times2}
       \longrightarrow\mathbb Q_p^\times/\mathbb Q_p^{\times2}\right).
\]
Write $A=\prod_i k_i$ and let $k_i(\sqrt{\alpha_i})$ denote the
quadratic \'etale algebra $k_i[t]/(t^2-\alpha_i)$, split when
$\alpha_i$ is a square. Put $A(\sqrt\alpha)=\prod_i k_i(\sqrt{\alpha_i})$. The quartic
algebra $B_\alpha$ attached to $\alpha$ satisfies
\[
 2j(B_\alpha)=v_p N_{A/\mathbb Q_p}\mathfrak d(A(\sqrt\alpha)/A)
 \in 2\mathbb Z_{\ge0}.
\]
The local mass polynomial is
\[
 M_A(z):=|\operatorname{Aut}(A)|
 \sum_{\operatorname{Res}(B)\simeq A}
       \frac{z^{j(B)}}{|\operatorname{Aut}(B)|}
 =2^{1-r}\sum_{\alpha\in\ker N} z^{j(B_\alpha)}.
\]
\end{lemma}
\begin{proof}
The complement $\operatorname{Stab}_{S_4}(4)\simeq S_3$ selects a lift
of $\rho$ to $V_4\rtimes S_3$. Write $V_\rho$ for $V_4$ with the action
through $\rho$. Other lifts differ by cocycles in $V_\rho$, and quotienting
by $V_4$-conjugacy gives $H^1(\mathbb Q_p,V_\rho)$. Elements of $V_4$
swap the two edges in an even number of pairings, giving the exact sequence
\[
 1\longrightarrow V_\rho\longrightarrow
 \operatorname{Res}_{A/\mathbb Q_p}\mu_2
 \xrightarrow{N}\mu_2\longrightarrow1,
\]
split by the diagonal since $[A:\mathbb Q_p]=3$. On $H^1$, Shapiro's
lemma and Kummer theory identify the last map with the norm on
squareclasses. Hence $H^1(\mathbb Q_p,V_\rho)=\ker N$.

Choosing the edge through $4$ in each pairing gives a section equivariant
under the complement. On the stabilizer $G_{k_i}$ of a pairing, its
cocycle coordinate records the interchange of the edges. Their quadratic
character $\eta_i$ thus cuts out $k_i(\sqrt{\alpha_i})$. By
Proposition~\ref{prop:algebra},
\[
 \sum_i\operatorname{Ind}_{G_{k_i}}^{G_{\mathbb Q_p}}\eta_i
 =\chi_6-\chi_3=\chi_4-1
\]
as characters on $G_{\mathbb Q_p}$. Let $f_i$ be the residue degree
of $k_i$. Induction of Artin conductors and the quadratic
conductor--discriminant formula give
\begin{align*}
 a(B_\alpha)-a(A)
   &=\sum_i f_i\,v_{k_i}\mathfrak d(k_i(\sqrt{\alpha_i})/k_i)\\
   &\equiv \sum_i f_i v_{k_i}(\alpha_i)
    =v_p(N_{A/\mathbb Q_p}\alpha)\equiv0\pmod2.
\end{align*}
The first congruence uses the discriminant $4\alpha_i$ of the basis
$(1,t)$, and the last uses $\alpha\in\ker N$.

The $\operatorname{Aut}(A)$-orbits in $\ker N$ correspond to
isomorphism classes of $B$. For a lift $\widetilde\rho$
representing $\alpha$, the centralizer of its image fits into
\[
 1\longrightarrow V_\rho^{G_{\mathbb Q_p}}\longrightarrow
 \operatorname{Aut}(B_\alpha)\longrightarrow
 \operatorname{Stab}_{\operatorname{Aut}(A)}(\alpha)
 \longrightarrow1.
\]
Indeed, a lift of a stabilizing automorphism to the chosen complement
takes $\widetilde\rho$ to a $V_4$-conjugate. Correcting by that conjugation
gives an element of the centralizer. Taking invariants in the split
norm sequence gives $|V_\rho^{G_{\mathbb Q_p}}|=2^{r-1}$, hence
\[
 \frac{|\operatorname{Aut}(A)|}{|\operatorname{Aut}(B_\alpha)|}
   =2^{1-r}\,|\operatorname{Aut}(A)\cdot\alpha|.
\]
Summing over the orbits gives $M_A(z)$.
\end{proof}

\begin{lemma}\label{lem:localmass}
For odd $p$, if $r$ is the number of field factors of $A$, then
$M_A(z)=1+(2^{r-1}-1)z$.  For $p=2$, $M_A$ is the polynomial in
Table~\ref{tab:M1} for the type of $A$.
\end{lemma}
\begin{proof}
Write $A=\prod_i k_i$ with residue degrees $f_i$. For odd $p$ each
$k_i$ has four squareclasses, two of them units. The diagonal splits the
norm on squareclasses and on unit classes, so $|\ker N|=4^{r-1}$ and
$2^{r-1}$ classes are unramified in every factor. These have $j=0$.
For every other class the ramified factors have discriminant exponent
one by tameness. Thus Lemma~\ref{lem:locallifts} gives
\[
 0<2j(B_\alpha)=
 \sum_{i:\,k_i(\sqrt{\alpha_i})/k_i\ \mathrm{ramified}}f_i
 \le 3.
\]
By parity $j=1$ for all these classes. Hence
$M_A(z)=2^{1-r}\bigl(2^{r-1}+(4^{r-1}-2^{r-1})z\bigr)$.

For $p=2$ let $\pi_k$ be a uniformizer of a field factor $k$, normalize
$v_k(\pi_k)=1$, and put $e_k=v_k(2)$ and
$\delta_k(\alpha)=v_k\mathfrak d(k(\sqrt\alpha)/k)$. Since
$1+8\mathcal O_k\subset k^{\times2}$, squareclass representatives
are $u$ and $\pi_k u$ with $u$ ranging over lifts of
$(\mathcal O_k/8\mathcal O_k)^\times$ modulo squares. For units put
\[
 d_k(u)=\max\{0\le h\le 2e_k:\ u\equiv x^2\pmod{\pi_k^h}
                              \text{ for some }x\in\mathcal O_k\}.
\]
The quadratic discriminant formula \cite[Proposition A.9]{Yang}
takes the form
\[
 \delta_k(u)=2e_k-2\lfloor d_k(u)/2\rfloor,\qquad
 \delta_k(\pi_k u)=2e_k+1.
\]
For $\alpha=(\alpha_i)$ write $N_{A/\mathbb Q_2}\alpha=2^a w$ with
$w\in\mathbb Z_2^\times$. Then
\[
 \alpha\in\ker N\quad\Longleftrightarrow\quad
 a\equiv0\pmod2\ \text{ and }\ w\equiv1\pmod8.
\]
In this case $2j(B_\alpha)=\sum_i f_i\delta_{k_i}(\alpha_i)$ by Lemma~\ref{lem:locallifts}.

For the unramified quadratic and cubic fields use the integral power
bases given by $x^2+x+1$ and $x^3+x+1$. The ramified quadratic fields
$\mathbb Q_2(\sqrt d)$ have uniformizer $1+\sqrt d$ for $d=-1,3$ and
$\sqrt d$ for $d=\pm2,\pm6$. In a totally ramified cubic field all
units are cubes by Hensel's lemma over the residue field $\mathbb F_2$,
so a uniformizer can be scaled to $\sqrt[3]2$. In these bases norms are
determinants of multiplication. To evaluate $d_k(u)$ test
\[
 u\equiv x^2\bmod\pi_k^h
 \quad\Longleftrightarrow\quad v_2(N_{k/\mathbb Q_2}(u-x^2))\ge f_k h
 \qquad (v_2(0)=+\infty),
\]
with $f_k$ the residue degree and $x$ ranging modulo $8\mathcal O_k$.
Summing $2^{1-r}z^{j(B_\alpha)}$ over the norm kernel gives
Table~\ref{tab:M1}.

\begin{table}[htbp]
\centering
\begin{tabular}{lcc}
\toprule
Type of $A$ & $M_A(z)$ & Cubic mass \\
\midrule
$(111)$&$1+3z^2+6z^3+6z^4$&$1/6$\\
$(21)$&$1+z^2+4z^3+2z^4$&$1/2$\\
$(3)$&$1+3z^3$&$1/3$\\
$(1^21)_0$&$1+z+2z^3+4z^4$&$1/4$\\
$(1^21)_4$&$1+z+2z^2+4z^4$&$1/4$\\
$(1^3)$&$1+z+2z^3$&$1/4$\\
\bottomrule
\end{tabular}
\caption{Dyadic local mass polynomials. The last column sums
$2^{-a(A)}/|\operatorname{Aut}(A)|$ over the cubic algebras of each
type. The subscripts $0,4$ give the cubic discriminant modulo $8$.}
\label{tab:M1}
\end{table}

For example, let $A=\mathbb Q_2\times k$ with $k=\mathbb Q_2(i)$ and
$\pi=1+i$. The norm kernel consists of the classes $([N\alpha],[\alpha])$
for $[\alpha]\in k^\times/k^{\times2}$. The eight unit classes are
$u=i^a(1+2i)^b5^c$ with $a,b,c\in\{0,1\}$. Indeed, $N(1+2i)=5$,
$i$ is nonsquare modulo $2$, and $5$ defines the unramified quadratic
extension of $k$. Thus $[Nu]=[5^b]$ is unramified over $\mathbb Q_2$.
For $a=1$, $u$ is nonsquare modulo $2$. For $a=0$, $b=1$, it is
$1+2i\bmod4$, while the unit squares modulo $4$ are $\pm1$. Hence
\[
 \delta_k(u)=
 \begin{cases}4,&a=1,\\2,&a=0,\ b=1,\\0,&a=b=0,\end{cases}
 \qquad
 (\delta_k(\pi u),\delta_{\mathbb Q_2}(N(\pi u)))=(5,3),
\]
where the last pair uses $N\pi=2$. Since
$2j=\delta_k(\alpha)+\delta_{\mathbb Q_2}(N\alpha)$,
the row $(1^21)_4$ is $M_A(z)=\tfrac12(2+2z+4z^2+8z^4)$.
\end{proof}

\FloatBarrier

For each prime $p$, sum over the quartic local algebras to form
\[
 S_p(z)=\sum_{B/\mathbb Q_p\text{ quartic \'etale}}
       \frac{p^{-a(\operatorname{Res}(B))}z^{j(B)}}{|\operatorname{Aut}(B)|}.
\]

\begin{lemma}\label{lem:aggregate}
The local mass sums are
\[
 S_p(z)=
 \begin{cases}
 1+p^{-1}+p^{-2}+(1+p^{-1})z,&p>2,\\
 \dfrac74+\dfrac34z+\dfrac32z^2+5z^3+4z^4,&p=2.
 \end{cases}
\]
In particular, $S_2(0)=7/4$ and $S_2(1/2)=27/8$.
\end{lemma}
\begin{proof}
Grouping quartic algebras by their cubic resolvents gives
\[
 S_p(z)=\sum_{A/\mathbb Q_p\text{ cubic \'etale}}
        \frac{p^{-a(A)}}{|\operatorname{Aut}(A)|}\,M_A(z).
\]
For $(111),(21),(3),(1^21),(1^3)$, respectively, the cubic masses
are $1/6,1/2,1/3,p^{-1},p^{-2}$ by \cite[Table 1]{BTT}, after
multiplication by $1+p^{-1}+p^{-2}$. The last includes wild total
ramification at $3$. For $p>2$, Lemma~\ref{lem:localmass} gives
\[
 S_p(z)=\frac{1+3z}{6}+\frac{1+z}{2}+\frac13
                  +\frac{1+z}{p}+\frac1{p^2}
       =1+p^{-1}+p^{-2}+(1+p^{-1})z.
\]

At $2$ the unramified masses are again $1/6,1/2,1/3$. The two
ramified quadratic fields with discriminant exponent $2$ contribute
$2/(2\cdot2^2)=1/4$ and the four with exponent $3$ contribute
$4/(2\cdot2^3)=1/4$. The totally ramified cubic has exponent $2$
and trivial automorphism group. Weighting each polynomial in
Table~\ref{tab:M1} by the last column gives the stated $S_2(z)$.
Its normalized mean is $S_2(z)/S_2(0)$.
\end{proof}

Collect the local masses $[z^j]S_p(z)$ by index, defining the
nonnegative coefficients $\alpha(m)$ by
\[
 \Lambda(s):=\sum_{m\ge1}\frac{\alpha(m)}{m^s}
 =\frac5{42\zeta(3)}S_2(2^{-s})
      \prod_{p>2}\left(1+q_pp^{-s}\right),
 \qquad q_p=\frac{p^2+p}{p^2+p+1},
\]
initially for $\operatorname{Re}s>1$.
The coefficients vanish unless $m=2^jn$ with $0\le j\le4$
and $n$ odd and squarefree.

\begin{proposition}\label{prop:fixedindex}
For each fixed $m\ge1$,
\[
 C_m(H):=\sum_{D_F\le H}a_F(m)=\alpha(m)H+o_m(H).
\]
Uniformly for $H\ge1$ and $m\ge1$,
\[
 C_m(H)\ll H\tau_3(m).
\]
\end{proposition}
\begin{proof}
Restriction to a decomposition group preserves the action on pairings,
so $\operatorname{Res}(K_p)=F_p$.
Hence $f(K)=m$ prescribes $j(K_p)=v_p(m)$ at every $p$,
and $D_F\le H$ becomes $D_K\le m^2H$. For $p\nmid2m$ the condition
$j=0$ includes all algebras with discriminant exponent at most one
(their inertia is trivial or generated by a transposition). Thus the
specifications are acceptable in \cite[Theorem 2]{BSW}.
An $S_4$-quartic field has automorphism weight one. Combining the
global and infinite factors gives
$\tfrac12(\tfrac1{24}+\tfrac14+\tfrac18)=\tfrac5{24}$, so
\[
 \lim_{H\to\infty}\frac{C_m(H)}H
 =\frac{5m^2}{24}\prod_p\left((1-p^{-1})
  \sum_{\substack{B/\mathbb Q_p\ \text{quartic \'etale}\\j(B)=v_p(m)}}
       \frac{p^{-a(B)}}{|\operatorname{Aut}(B)|}\right).
\]
Absorb $m^2=\prod_p p^{2v_p(m)}$ into the product. Since
$a(B)-2j(B)=a(\operatorname{Res}(B))$, the series of these limits is
\[
 \frac5{24}\prod_p\bigl((1-p^{-1})S_p(p^{-s})\bigr)
 =\frac5{42\zeta(3)}S_2(2^{-s})\prod_{p>2}(1+q_pp^{-s})=\Lambda(s).
\]
Here $\operatorname{Re}s>1$, and Lemma~\ref{lem:aggregate} gives
$(1-p^{-1})S_p(0)=1-p^{-3}$ at every prime, with $S_2(0)=7/4$.
Finally, Lemma~\ref{lem:analytic} and
\eqref{eq:torsion-mean} give
$C_m(H)\ll\tau_3(m)\sum_{D_F\le H}h_2(F)\ll H\tau_3(m)$.
\end{proof}

Put
\[
 J(s)=\frac{5}{42\zeta(3)}(1-2^{-s})S_2(2^{-s})
             \prod_{p>2}(1-p^{-s})(1+q_pp^{-s}).
\]
Then $\Lambda(s)=\zeta(s)J(s)$ for $\operatorname{Re}s>1$.

\begin{lemma}\label{lem:alphasums}
With $\kappa=J(1)=2C_6$ and $c_\alpha=\kappa\gamma+J'(1)$, one has
\begin{align*}
 \sum_{m\le Z}\alpha(m)&=\kappa Z+O(Z^{1/2}),\\
 \sum_{m\le Z}\frac{\alpha(m)}m
 &=\kappa\log Z+c_\alpha+O(Z^{-1/2}).
\end{align*}
Here $\gamma$ is Euler's constant. The logarithmic derivative of
the Euler product for $J$ converges absolutely at one.
\end{lemma}
\begin{proof}
For odd $p$ we have
\[
 1+q_px=(1+x)\left(1-\frac{x}{(p^2+p+1)(1+x)}\right).
\]
Thus the coefficients $h(d)$ of $\zeta(2s)J(s)$ satisfy
\[
 \sum_{d\ge1}\frac{h(d)}{d^s}=\zeta(2s)J(s)
 =\frac{5}{42\zeta(3)}\frac{S_2(2^{-s})}{1+2^{-s}}
 \prod_{p>2}\left(1-\frac1{(p^2+p+1)(p^s+1)}\right).
\]
Since $\Lambda(s)=\zeta(s)J(s)$ and $\zeta(s)/\zeta(2s)=\sum_k\mu^2(k)k^{-s}$
for the M\"obius function $\mu$, we have $\alpha=h*\mu^2$.
At $\operatorname{Re}s=1/2$ the odd factor has nonconstant absolute coefficient sum
$p^{-1/2}/((p^2+p+1)(1-p^{-1/2}))\ll p^{-5/2}$, and the dyadic
series converges absolutely. Thus $\sum_d|h(d)|/\sqrt d<\infty$.
The estimate $\sum_{k\le x}\mu^2(k)=x/\zeta(2)+O(\sqrt x)$ now gives
\[
 \sum_{m\le Z}\alpha(m)
 =\frac{Z}{\zeta(2)}\sum_{d\le Z}\frac{h(d)}d
   +O\!\left(\sqrt Z\sum_{d\le Z}\frac{|h(d)|}{\sqrt d}\right)
 =\kappa Z+O(\sqrt Z).
\]
Here $Z\sum_{d>Z}|h(d)|/d\le\sqrt Z\sum_{d>Z}|h(d)|/\sqrt d$
and $\zeta(2)^{-1}\sum_d h(d)/d=J(1)=\kappa$.

With $E(t)=\sum_{m\le t}\alpha(m)-\kappa t=O(\sqrt t)$, partial
summation gives
\[
 \sum_{m\le Z}\frac{\alpha(m)}m
 =\kappa\log Z+c_\alpha+O(Z^{-1/2}),\qquad
 c_\alpha=\kappa+\int_1^\infty\frac{E(t)}{t^2}\,dt.
\]
For $\operatorname{Re}s>1$, the same partial summation yields
\[
 \Lambda(s)=\frac{\kappa s}{s-1}+s\int_1^\infty E(t)t^{-s-1}\,dt .
\]
The integral is holomorphic for $\operatorname{Re}s>1/2$. Comparing constant terms
with $\Lambda(s)=\zeta(s)J(s)$ gives $c_\alpha=\kappa\gamma+J'(1)$.
For $\sigma=\operatorname{Re}s\ge3/4$, each odd factor of $J$ differs
from one by $(q_p-1)p^{-s}-q_pp^{-2s}\ll p^{-2-\sigma}+p^{-2\sigma}$.
Its derivative satisfies the same bound times $\log p$, justifying
termwise differentiation at one.

Finally, $S_2(1/2)=27/8$ and
\[
 (1-p^{-3})(1-p^{-1})(1+q_p/p)
 =1-p^{-2}-2p^{-3}+2p^{-4}
 =(1-p^{-2})\left(1-\frac2{p^2(p+1)}\right).
\]
Inserting the Euler product for $1/\zeta(3)$ into $J(1)$ gives
$\kappa=(45/256)\prod_{p>2}(1-p^{-2}-2p^{-3}+2p^{-4})=2C_6$.
The second expression for $C_6$ in Theorem~\ref{thm:main} follows
from $\prod_{p>2}(1-p^{-2})=8/\pi^2$.
\end{proof}

\section{Uniform counting at fixed resolvent index}\label{sec:uniform}
Following Bhargava \cite[Section 2 and Proposition 18]{Bha05}, write
$V_{\mathbb Z}$ for the rank-twelve lattice of pairs of integral ternary
quadratic forms and $G_{\mathbb Z}=\mathrm{GL}_2(\mathbb Z)\times
\mathrm{SL}_3(\mathbb Z)$ for the acting group. A \emph{totally irreducible}
orbit parametrizes an order in an $S_4$-quartic field together with cubic
resolvent data \cite[Section 4.1]{BBP}. These data are unique for maximal
orders. For signature $(4-2i,i)$ the real stabilizer orders are
$(n_0,n_1,n_2)=(24,4,8)$.

\begin{lemma}[Counting with congruence conditions]\label{lem:periodic}
Let $M\ge1$, and let $\Omega\subset V_{\mathbb Z}/MV_{\mathbb Z}$
be invariant under $G_{\mathbb Z}$. Denote by $N^{(i)}(\Omega;D)$ the
number of totally irreducible parameter orbits of signature $i$,
absolute discriminant at most $D$, and reduction in $\Omega$.
For every $\epsilon>0$, uniformly for $D\ge2$, $M$, and $\Omega$,
\[
 N^{(i)}(\Omega;D)
 =\frac{\zeta(2)^2\zeta(3)}{2n_i}\frac{|\Omega|}{M^{12}}D
 +O_\epsilon\!\left(D^{23/24+\epsilon}
                       +M^{12}D^{11/12+\epsilon}\right).
\]
In particular, the error is $O_\epsilon(M^{12}D^{23/24+\epsilon})$.
\end{lemma}
\begin{proof}
In Bhargava's fundamental-domain average \cite[Sections 2.1--2.2]{Bha05}
the weight is the reciprocal stabilizer order, hence one on totally
irreducible orbits. The restriction to $\Omega$ respects orbits by
$G_{\mathbb Z}$-invariance. In the strict bounds of \cite{BBP} we use
$\lfloor D\rfloor+1$, changing the main term by $O(1)$.

Let $a_{11}$ be the first diagonal coefficient of the first form.
Under the given signature and discriminant bounds, \cite[Theorem 4.11]{BBP}
gives the average number of points with $a_{11}\ne0$ in each class $r\bmod M$ as
\[
 M^{-12}N^{(i)}(1,D)+O(D^{11/12}),
\]
where $N^{(i)}(1,D)$ is the unrestricted totally irreducible count
in the notation of \cite{BBP}, with the inclusive cutoff above.
In \cite[(19)]{BBP} the powers of $D$ are at most $11/12$ and the
denominators at least one, so the error is uniform in $r,M$.
Totally irreducible points with $a_{11}=0$ and points with $a_{11}\ne0$
that fail total irreducibility contribute $O_\epsilon(D^{11/12+\epsilon})$
in total \cite[Lemmas 4.9--4.10]{BBP}. Summing over $r\in\Omega$ gives
\[
 N^{(i)}(\Omega;D)=\frac{|\Omega|}{M^{12}}N^{(i)}(1,D)
       +O_\epsilon\bigl((1+|\Omega|)D^{11/12+\epsilon}\bigr).
\]
Now use $|\Omega|\le M^{12}$ and
$N^{(i)}(1,D)=\zeta(2)^2\zeta(3)D/(2n_i)+O_\epsilon(D^{23/24+\epsilon})$
from \cite[Lemma 4.2]{BBP}.
\end{proof}

Call an order \emph{bad} at $p$ if it is nonmaximal there, or maximal
and overramified. The overramified quartic splitting types are
$(1^4),(1^21^2),(2^2)$.

\begin{lemma}\label{lem:simultaneousbad}
For squarefree $q$ and $D>0$, the number of totally irreducible
parameter orbits of signature $i$ and absolute discriminant at most
$D$ whose orders are bad at every $p\mid q$ is $\ll D6^{\omega(q)}q^{-2}$,
uniformly in $q,D$.
\end{lemma}
\begin{proof}
Let $M^{(i)}(q,D)$ count the underlying orders with these conditions,
each counted once. By \cite[Lemma 5.2]{BBP},
$M^{(i)}(q,D)\ll D6^{\omega(q)}q^{-2}$.
An order of content $c$ is uniquely $R=\mathbb Z+cR_0$ with $R_0$
primitive. Then $[R_0:R]=c^3$, so $|\operatorname{Disc}(R_0)|
=|\operatorname{Disc}(R)|/c^6$, and $R$ contributes
$\sigma_1(c)=\sum_{a\mid c}a$ orbits \cite[Corollary 4]{Bha04}.
Since $R\otimes\mathbb Z_p=R_0\otimes\mathbb Z_p$ for $p\nmid c$,
the number of orbits is at most
\begin{align*}
 \sum_{c\ge1}\sigma_1(c)\,
          M^{(i)}\!\left(q/(q,c),D/c^6\right)
 &\ll\frac{D6^{\omega(q)}}{q^2}
          \sum_{c\ge1}\frac{\sigma_1(c)(q,c)^2}{c^6}\\
 &\le\frac{D6^{\omega(q)}}{q^2}
          \sum_{c\ge1}\frac{\sigma_1(c)}{c^4}.
\end{align*}
The last series is $\zeta(4)\zeta(3)$.
\end{proof}

\subsection{The squarefree sieve}\label{sec:sieve}

\begin{lemma}\label{lem:localencoding}
There is an absolute integer $B_0$ such that for each $j$, maximality
of a quartic order at $2$ and the condition $j(B)=j$ on its
$\mathbb Q_2$-algebra $B$ are jointly determined modulo $2^{B_0}$.
For odd $p$ and each $j\in\{0,1\}$, maximality and the condition $j(B)=j$
on the local algebra are jointly determined modulo $p^2$. Among maximal
orders the overramified types are exactly those with $j(B)=1$.
\end{lemma}
\begin{proof}
For tame inertia $I$, the conductor of the permutation action on
$\Omega$ is $|\Omega|-\#(I\backslash\Omega)$. Up to conjugacy, the
actions on letters and pairings give
\[
 2j(B)=a(B)-a(\operatorname{Res}(B))=
 \begin{cases}
 0,&I=\langle1\rangle,\ \langle(12)\rangle,\ \langle(123)\rangle,\\
 2,&I=\langle(12)(34)\rangle,\ \langle(1234)\rangle.
 \end{cases}
\]
In the last two cases the inertia orbits on the letters have sizes
$(2,2)$ or $(4)$, precisely the overramified types.

At $p=3$, nontrivial wild inertia is a normal $C_3$ in $I$. It acts
transitively on pairings, so the resolvent is a field and
Lemma~\ref{lem:localmass} gives $j(B)=0$. On letters its unique fixed
point is $I$-stable, excluding overramification.
For a maximal order the overramified types are detected modulo $p$
by a quadruple intersection point or two double points of the conics
over $\overline{\mathbb F}_p$. Maximality is determined modulo $p^2$
\cite[Sections 4.3 and 5]{BBP}.

At $2$ the finitely many maximal quartic orders correspond to compact
$G_4(\mathbb Z_2)$-orbits, with $G_4$ the group acting on pairs of
ternary forms in \cite[Table 1 and Theorem 3.1]{BSW}. The stabilizer
over $\mathbb Q_2$ is the finite group $\operatorname{Aut}(B)$
\cite[Corollary 3.2]{BSW}. Since $\dim G_4=\operatorname{rank} V_{\mathbb Z}=12$, the
orbit map has invertible differential, so each orbit is open by the
$2$-adic inverse function theorem. Each compact open orbit is a finite
union of residue classes, giving a common modulus $2^{B_0}$ for all of them.
\end{proof}

\begin{proposition}[Uniform fixed-index count]\label{prop:uniformindex}
Let $m=2^jn$ with $0\le j\le4$ and $n$ odd and squarefree, and put
$D=m^2H$. For every $\epsilon>0$, uniformly for $H\ge2$ and $R\ge1$,
\[
 C_m(H)=\alpha(m)H+
 O_\epsilon\!\left(DR^{-1+\epsilon}
                  +n^{24}R^{25}D^{23/24+\epsilon}\right).
\]
For $0<r<1/600$, put $d(r)=\min\{r,1/24-25r\}$. Uniformly for
$H\ge2$ and $m\ge1$,
\[
 C_m(H)=\alpha(m)H+O_\epsilon\!\left(m^{26}H^{1-d(r)+\epsilon}\right).
\]
Outside the indicated support, both $C_m(H)$ and $\alpha(m)$ are zero.
\end{proposition}
\begin{proof}
At primes dividing $2n$ prescribe maximality, with exponent $j$ at $2$
and overramification at each $p\mid n$. For squarefree $q$ coprime to
$2n$, let $A_{m,q}(D)$ count totally irreducible orbits satisfying
these conditions, of absolute discriminant at most $D$, and bad at
every $p\mid q$. Such $p$ divide the discriminant to order at least
two, by the index formula in the nonmaximal case and by $j(B)=1$ for the
local algebra of an overramified maximal order. Thus $q^2\le D$ if $A_{m,q}(D)>0$.

Inclusion--exclusion leaves one orbit for each maximal order with
$f(K)=m$ by Lemma~\ref{lem:localencoding}. Since $D=m^2H$, this gives
\[
 C_m(H)=\sum_q\mu(q)A_{m,q}(D),
\]
where all $q$-sums are over squarefree integers coprime to $2n$.

The conditions define a set $\Omega$ modulo $M=2^{B_0}n^2q^2$.
Summing over signatures gives $\sum_i(2n_i)^{-1}=5/24$. Put
$\delta_{m,q}=(|\Omega|/M^{12})(5/24)\zeta(2)^2\zeta(3)$.
Lemmas~\ref{lem:periodic} and \ref{lem:simultaneousbad} give
\[
 A_{m,q}(D)=\delta_{m,q}D+
   O_\epsilon(n^{24}q^{24}D^{23/24+\epsilon}),\qquad
 A_{m,q}(D)\ll D\,6^{\omega(q)}q^{-2}.
\]
For fixed $m,q$, letting $D\to\infty$ gives
$0\le\delta_{m,q}\ll6^{\omega(q)}q^{-2}$. This summable majorant
also bounds $A_{m,q}(D)/D$, so dominated convergence and
Proposition~\ref{prop:fixedindex} identify
\[
 \sum_q\mu(q)\delta_{m,q}
  =\lim_{H\to\infty}\frac{C_m(H)}{m^2H}=\frac{\alpha(m)}{m^2}.
\]
Splitting at $R$ now gives
\begin{align*}
 |C_m(H)-\alpha(m)H|
 &\ll_\epsilon n^{24}D^{23/24+\epsilon}\sum_{q\le R}q^{24}
        +D\sum_{q>R}6^{\omega(q)}q^{-2}\\
 &\ll_\epsilon n^{24}R^{25}D^{23/24+\epsilon}+DR^{-1+\epsilon}.
\end{align*}
Set $R=H^r$ and use $\epsilon'=\min\{\epsilon,1/48\}$ in this bound.
Since $n\le m$ and $24+2(23/24+\epsilon')\le26$,
\[
 |C_m(H)-\alpha(m)H|
 \ll_\epsilon m^{26}H^\epsilon
     (H^{1-r}+H^{23/24+25r})
 \ll_\epsilon m^{26}H^{1-d(r)+\epsilon}.
\]
\end{proof}

\section{Uniform coefficient sums outside the exceptional set}\label{sec:almostall}

\subsection{Exceptional resolvents}
The error in Proposition~\ref{prop:convexfixed}, divided by $x$, contains
$D_F^{1/8}x^{-1/4}$. For shorter sums we use a zero-free region.
Fix $\delta=1/(1280(4!)^2)$. For $n=3,4$, let $\mathcal B_n$
consist of the degree-$n$ $S_n$-fields $E$ for which the standard
$L$-function $L(s,\rho_E)$ has a zero in
\[
 \operatorname{Re}s\ge1-\delta,\qquad |\operatorname{Im}s|\le D_E^2.
\]
A cubic resolvent $F$ is \emph{exceptional} if $F\in\mathcal B_3$ or
$\mathcal L_2(F)\cap\mathcal B_4\ne\varnothing$, with $\mathcal L_2(F)$ as in
Proposition~\ref{prop:CT}.

\begin{lemma}\label{lem:badfields}
For $n=3,4$ and $H\ge2$,
\[
 \#\{E\in\mathcal B_n:D_E\le H\}\ll H^{1/16},\qquad
 \#\{F:D_F\le H,\ F\text{ exceptional}\}\ll H^{1/16}.
\]
For $0\le\epsilon<1/16$,
\[
 \sum_{F\text{ exceptional}}h_2(F)D_F^{-5/8+\epsilon}<\infty.
\]
\end{lemma}
\begin{proof}
Put $G=S_n$, $g=|G|$, and let $N$ be its unique minimal nontrivial
normal subgroup ($A_3$ or $V_4$, respectively). Following
\cite[Theorem 6.1]{LTZ}, let $N_{M/M^N}(\sigma,T)$ count the zeros of
$\zeta_M/\zeta_{M^N}$ in $\operatorname{Re}s\ge\sigma$, $|\operatorname{Im}s|\le T$.
For distinct Galois $G$-extensions $M_1,M_2$, the subgroup
$\operatorname{Gal}(M_i/(M_1\cap M_2))$ is nontrivial and normal, hence contains $N$.
Thus $M_1\cap M_2=M_1^N\cap M_2^N$. Only the diagonal contributes
to the intersection multiplicity, so the theorem with error parameter one gives
\[
 \sum_{\substack{\operatorname{Gal}(M/\mathbb Q)\simeq G\\D_M\le Q}}
 N_{M/M^N}(\sigma,T)
 \ll_G (QT^g)^{9g(1-\sigma)}(\log QT)^{C_G}
 \qquad(0\le\sigma\le1,\ Q,T\ge2).
\]
For the normal closure $M$ of $E$, Artin formalism gives
\[
 \frac{\zeta_M(s)}{\zeta_{M^N}(s)}=
 \begin{cases}
 L(s,\rho_E)^2,& n=3,\\
 L(s,\rho_E)^3 L(s,\rho_E\otimes\operatorname{sgn})^3,& n=4.
 \end{cases}
\]
Indeed, subtracting the regular character of $G/N$ (inflated to $G$)
from that of $G$ leaves each irreducible character nontrivial on $N$
with multiplicity its degree. For $n=3,4$ the standard character is
induced from a nontrivial one-dimensional character as in the proof of
Lemma~\ref{lem:analytic}, so its $L$-function is entire. For $n=4$,
with $\eta$ the nontrivial character of $H_3/H_6$,
\[
 \rho_E\otimes\operatorname{sgn}
   =\operatorname{Ind}_{H_3}^{S_4}
       (\eta\cdot\operatorname{sgn}|_{H_3}).
\]
The inducing character is nontrivial since its induction is irreducible
of degree three. This factor is therefore entire as well.

For every ramification subgroup $I$, faithfulness of the action on
letters gives $g-\dim\mathbb C[G]^I\le g(n-\dim(\mathbb C^n)^I)$.
Summing with the Artin conductor weights gives $D_M\le D_E^g$.
Each $E\in\mathcal B_n$ with $D_E\le H$ thus contributes a zero for
$(Q,T,\sigma)=(H^g,H^2,1-\delta)$. A fixed $M$ has $O_G(1)$
degree-$n$ subfields, so
\[
 \#\{E\in\mathcal B_n:D_E\le H\}
 \ll_G H^{27g^2\delta}(\log H)^{C_G}\ll H^{1/16},
\]
since $27g^2\delta\le27/1280<1/16$.
Each $L\in\mathcal L_2(F)$ determines $F$ and satisfies $D_L\le64D_F$,
so the number of exceptional $F$ with $D_F\le H$ is bounded by
\[
 \#\{F\in\mathcal B_3:D_F\le H\}
 +\#\{L\in\mathcal B_4:D_L\le64H\}\ll H^{1/16}.
\]
Minkowski's bound and the ideal divisor bound give
$h_2(F)\ll_{\epsilon'} D_F^{1/2+\epsilon'}$. Taking
$0<\epsilon'<1/16-\epsilon$, we obtain
\[
 \sum_{F\ \mathrm{exceptional}} h_2(F)D_F^{-5/8+\epsilon}
 \ll_{\epsilon'}\sum_{j\ge0}2^{j(-1/16+\epsilon+\epsilon')}<\infty.\qedhere
\]
\end{proof}

\subsection{Long coefficient sums}
\begin{proposition}\label{prop:longfixed}
Put $\lambda=\delta/32$.
For each fixed $\nu>0$, uniformly for nonexceptional cubic fields $F$
and $x\ge D_F^\nu$,
\[
 \begin{aligned}
 \sum_{m\le x}p_F(m)&=r_Fx+O_\nu(x^{1-\lambda}),\\
 A_F(x)&=r_Fx+O_\nu(h_2(F)x^{1-\lambda}).
 \end{aligned}
\]
\end{proposition}
\begin{proof}
If $D_F\le2x$, the error factor in Proposition~\ref{prop:convexfixed}
with $\epsilon=1/32$ satisfies $D_F^{5/32}x^{25/32}\ll x^{15/16}$.
Otherwise, for $E=F$ or $E\in\mathcal L_2(F)$,
\[
 2x<D_F\le D_E\le64D_F\le64x^{1/\nu}.
\]
Nonexceptionality gives $L(s,\rho_E)\ne0$ for $\operatorname{Re}s\ge1-\delta$,
$|\operatorname{Im}s|\le x^2+2$, since $D_E^2>x^2+2$.

For $|t|\le x^2$ put $s_0=1+\delta/4+it$. On $|s-s_0|\le3\delta/4$
choose the branch of $\log L(s,\rho_E)$ given by the Euler product at $s_0$.
Write $M(r)=\max_{|s-s_0|\le r}|\log L(s,\rho_E)|$.
Convexity and $D_E\le64x^{1/\nu}$ give $\log|L(s,\rho_E)|\le C_\nu\log(2x)$
on the outer disc. The Euler product gives $M(\delta/8)\ll1$, and
Borel--Carath\'eodory then gives $M(\delta/2)\ll_\nu\log(2x)$.
Hadamard's three-circle theorem now yields, with $\theta=\log3/\log4<1$,
\[
 M(3\delta/8)\le M(\delta/8)^{1-\theta}M(\delta/2)^\theta
       \ll_\nu(\log(2x))^\theta .
\]
Since $4\lambda=\delta/8$, the disc of radius $3\delta/8$ contains
$[1-4\lambda,1+4\lambda]+it$. Exponentiating and using the Euler product for
$\operatorname{Re}s\ge1+4\lambda$
gives, for every $\epsilon>0$,
\[
 |L(s,\rho_E)|\ll_{\nu,\epsilon}x^\epsilon
 \qquad(\operatorname{Re}s\ge1-4\lambda,\quad
        |\operatorname{Im}s|\le x^2).
\]

As in Proposition~\ref{prop:convexfixed}, take $(\Psi,w)=(P_F,1)$
or $(\Phi_F,h_2(F))$, with coefficients $c(m)$. Put $T=x^2$ and
$c_x=1+1/\log x$, with $x$ large enough that $c_x\le1+4\lambda$.
On the left and horizontal sides of $[1-4\lambda,c_x]\times[-T,T]$,
$L(s,\rho_E)$ and $G_E(s)$ are each $O_\nu(x^{\lambda/2})$ for
$E=F$ or $E\in\mathcal L_2(F)$, by this estimate and Lemma~\ref{lem:analytic}.
On the same sides convexity and the distance from the pole give
$|\zeta(\sigma+it)|\ll(1+|t|)^{4\lambda}$. Since $1+|\mathcal L_2(F)|\ll h_2(F)$,
\[
 |\Psi(\sigma+it)|\ll_\nu wx^\lambda(1+|t|)^{4\lambda}.
\]

For $x/2\le y\le2x$ truncate the Riesz integral for
$S(y)=\sum_{m\le y}c(m)(y-m)$ at height $T$. Its tail is
$\ll w\zeta(c_x)^3y^{c_x+1}/T\ll w(\log x)^3$.
Moving to $\operatorname{Re}s=1-4\lambda$ crosses the pole at $1$.
The new vertical integral, the two horizontal integrals and the tail give
\begin{align*}
 \left|S(y)-\tfrac12r_Fy^2\right|
 &\ll_\nu w\left(x^{2-3\lambda}
         \int_{\mathbb R}(1+|t|)^{-2+4\lambda}\,dt
       +x^{2+\lambda}T^{-2+4\lambda}+(\log x)^3\right)\\
 &\ll_\nu wx^{2-3\lambda}.
\end{align*}
Take $h=x^{1-2\lambda}\le x/2$ for large $x$. By
\eqref{eq:riesz-difference} and $r_F\ll_\nu x^{\lambda/2}$,
\[
 \left|\sum_{m\le x}c(m)-r_Fx\right|
 \ll_\nu r_Fh+wx^{2-3\lambda}/h\ll_\nu wx^{1-\lambda}.
\]
The two sums are $\sum_{m\le x}p_F(m)$ and $1+A_F(x)$. For bounded $x$
use Lemma~\ref{lem:analytic} and $D_F\le x^{1/\nu}$.
\end{proof}

\section{The residue average and the two-term asymptotic}\label{sec:proof}
To pass from the mean $\kappa=J(1)=2C_6$ of the fixed-index densities
to that of the residues, take $r=1/1000$ in Proposition~\ref{prop:uniformindex},
so $d=d(r)=1/1000$. Fix $0<b<d/(26+d)$ and put
\[
 c=\min\{b/2,(d-26b)/2,b\lambda,1/4\}>0.
\]

\begin{proposition}\label{prop:residueaverage}
Let $R(H)=\sum_{D_F\le H}r_F$. Then
\[
 R(H)=\kappa H+O_b(H^{1-c}).
\]
The constant
\[
 c_r=\kappa+\int_1^\infty\frac{R(t)-\kappa t}{t^2}\,dt
\]
is defined by an absolutely convergent integral, and
\[
 \sum_{D_F\le H}\frac{r_F}{D_F}
     =\kappa\log H+c_r+O_b(H^{-c}).
\]
\end{proposition}
\begin{proof}
Put $Z=H^b$. Counting the rectangle $D_F\le H$, $f(K)\le Z$ gives
\[
 \sum_{m\le Z}C_m(H)=\sum_{D_F\le H}A_F(Z).
\]
With $\epsilon=(d-26b)/2$, Proposition~\ref{prop:uniformindex} and
Lemma~\ref{lem:alphasums} give
\begin{align*}
 \frac1{HZ}\sum_{m\le Z}C_m(H)
 &=\frac1Z\sum_{m\le Z}\alpha(m)+O_\epsilon(H^{-d+\epsilon}Z^{26})\\
 &=\kappa+O_b(H^{-b/2}+H^{-(d-26b)/2}).
\end{align*}

On the right, $Z\ge D_F^b$ permits Proposition~\ref{prop:longfixed}
for nonexceptional $F$. For exceptional $F$ use
Proposition~\ref{prop:convexfixed} with $\epsilon=1/32$. By
\eqref{eq:torsion-mean} and Lemma~\ref{lem:badfields},
\begin{align*}
 \sum_{\substack{D_F\le H\\F\ \mathrm{nonexceptional}}}
       |A_F(Z)-r_FZ|
 &\ll_b Z^{1-\lambda}\sum_{D_F\le H}h_2(F)
 \ll_b HZ^{1-\lambda},\\
 \sum_{\substack{D_F\le H\\F\ \mathrm{exceptional}}}
       |A_F(Z)-r_FZ|
 &\ll Z^{25/32}H^{5/32}H^{17/32}H^{1/16}
  = Z^{25/32}H^{3/4}.
\end{align*}
Here $h_2(F)\ll H^{17/32}$ for each of the $O(H^{1/16})$
exceptional fields. Dividing by $HZ$ gives
\[
 \frac{1}{HZ}\sum_{D_F\le H}A_F(Z)
   =\frac{R(H)}{H}+O_b(H^{-b\lambda}+H^{-1/4}).
\]
Equating the two expressions gives $R(H)-\kappa H\ll_b H^{1-c}$.
Thus the integral defining $c_r$ converges absolutely, and partial
summation gives
\[
 \sum_{D_F\le H}\frac{r_F}{D_F}-\kappa\log H-c_r
   =\frac{R(H)-\kappa H}{H}-\int_H^\infty\frac{R(t)-\kappa t}{t^2}\,dt
   \ll_b H^{-c}.\qedhere
\]
\end{proof}

\begin{lemma}\label{lem:smallresolvent}
For fixed $0<\eta<1$, uniformly for $1\le U\le Y^{1-\eta}$,
\[
 \sum_{D_F\le U}A_F(Y/D_F)
 =Y\sum_{D_F\le U}\frac{r_F}{D_F}
   +O_\eta(Y^{1-\eta\lambda}+Y^{13/16}).
\]
\end{lemma}
\begin{proof}
For $D_F\le U$, $Y/D_F\ge Y^\eta\ge D_F^\eta$. By
Proposition~\ref{prop:longfixed} and partial summation in
\eqref{eq:torsion-mean}, the nonexceptional error is
\[
 \ll_\eta Y^{1-\lambda}\sum_{D_F\le U}h_2(F)D_F^{-1+\lambda}
 \ll_\eta Y^{1-\lambda}U^\lambda
 \le Y^{1-\eta\lambda}.
\]
For exceptional fields, Proposition~\ref{prop:convexfixed} with
$\epsilon=1/16$ and Lemma~\ref{lem:badfields} give
\[
 \sum_{\substack{D_F\le U\\F\ \mathrm{exceptional}}}
 |A_F(Y/D_F)-r_FY/D_F|
 \ll Y^{13/16}\sum_{F\ \mathrm{exceptional}}h_2(F)D_F^{-5/8}
 \ll Y^{13/16}.\qedhere
\]
\end{proof}

\begin{proof}[Proof of Theorem~\ref{thm:main}]
Put $Y=X^{1/2}$, $Z=Y^b$, $U=Y/Z$. For $D_F>U$ the bound
$D_Fm\le Y$ forces $m<Z$, so splitting at $U$ gives
\[
 N_6(Y^2)=\sum_{D_F\le U}A_F(Y/D_F)
       +\sum_{m\le Z}\bigl(C_m(Y/m)-C_m(U)\bigr).
\]
Lemma~\ref{lem:smallresolvent} with $\eta=b$ and
Proposition~\ref{prop:residueaverage} evaluate the first sum as
\[
 \kappa Y\log U+c_rY+O_b(YU^{-c}+Y^{1-b\lambda}+Y^{13/16}).
\]
For the second sum, Proposition~\ref{prop:uniformindex} gives the main terms
\[
 Y\sum_{m\le Z}\frac{\alpha(m)}m-U\sum_{m\le Z}\alpha(m).
\]
Since $U\le Y/m$ for $m\le Z$, the error for $0<\epsilon<d$ is
\[
 \ll_\epsilon Y^{1-d+\epsilon}\sum_{m\le Z}m^{25+d-\epsilon}
 \ll_\epsilon Y^{1-d+\epsilon}Z^{26+d-\epsilon}=Y^{1-\Delta+\epsilon(1-b)},
 \qquad \Delta=d-(26+d)b>0.
\]
Take $\epsilon=\Delta/2$ to get $O_b(Y^{1-\Delta/2})$.
For the two main terms, Lemma~\ref{lem:alphasums} and $UZ=Y$ give
\begin{align*}
 Y\sum_{m\le Z}\frac{\alpha(m)}m
   &=\kappa Y\log Z+c_\alpha Y+O(YZ^{-1/2}),\\
 -U\sum_{m\le Z}\alpha(m)
   &=-\kappa Y+O(YZ^{-1/2}).
\end{align*}
Adding the small-resolvent sum and using $\log U+\log Z=\log Y$ gives
\[
 N_6(Y^2)=\kappa Y\log Y+(c_r+c_\alpha-\kappa)Y+O_b(Y^{1-2\eta_6}),
\]
where $2\eta_6=\min\{(1-b)c,b\lambda,3/16,\Delta/2,b/2\}>0$.
Substituting $Y=X^{1/2}$ gives $C_6=\kappa/2$ and $c_6=c_r+c_\alpha-\kappa$.
\end{proof}

\section{The secondary constant and further counting results}\label{sec:consequences}
\subsection{The secondary constant}
Substituting $c_r$ from Proposition~\ref{prop:residueaverage} into
$c_6=c_r+c_\alpha-\kappa$ gives
\begin{equation}\label{eq:secondary-constant}
 c_6=c_\alpha+
     \int_1^\infty\frac{R(t)-\kappa t}{t^2}\,dt.
\end{equation}
By Lemma~\ref{lem:alphasums}, $c_\alpha=\kappa\gamma+J'(1)$.
Since $S_2(1/2)=27/8$ and $S_2'(1/2)=8$, the dyadic logarithmic
derivative at one is
\[
 \left(1-\frac{S_2'(1/2)}{2S_2(1/2)}\right)\log 2=-\frac5{27}\log 2 .
\]
For odd $p$ the corresponding coefficient of $\log p$ is
$1/(p-1)-q_p/(p+q_p)$. Thus
\[
 \frac{J'(1)}{J(1)}=-\frac5{27}\log2+
 \sum_{p>2}\frac{(2p+3)\log p}{(p-1)(p^2+2p+2)}.
\]
Using
\[
 \frac{2p+3}{(p-1)(p^2+2p+2)}
 =\frac2{p^2-1}+\frac1{(p+1)(p^2+2p+2)}
\]
and $\sum_p\log p/(p^2-1)=-\zeta'(2)/\zeta(2)$, we obtain
\[
 c_\alpha=\kappa\left(\gamma-\frac{23}{27}\log2
          -2\frac{\zeta'(2)}{\zeta(2)}
          +\sum_{p>2}\frac{\log p}{(p+1)(p^2+2p+2)}\right).
\]

For a finite approximation take $Z=H^\beta$, where $\beta>0$ is fixed
and $H\ge2$ is an integer. Since $Z\ge D_F^\beta$ for $D_F\le H$,
Proposition~\ref{prop:longfixed} applies to nonexceptional $F$ and
Proposition~\ref{prop:convexfixed} with $\epsilon=1/16$ bounds the rest. Thus
\[
\begin{aligned}
 \left|\sum_{D_F\le H}\frac1{D_F}
      \left(\frac1Z\sum_{m\le Z}p_F(m)-r_F\right)\right|
 &\ll_\beta Z^{-\lambda}\sum_{D_F\le H}\frac1{D_F}
       +Z^{-3/16}\sum_{F\text{ exceptional}}D_F^{-13/16}\\
 &\ll_\beta H^{-\beta\lambda}\log(2H)+H^{-3\beta/16}.
\end{aligned}
\]
Here \eqref{eq:torsion-mean} and $h_2(F)\ge1$ bound the first sum
by $O(\log(2H))$, and Lemma~\ref{lem:badfields} gives convergence
of the second. Proposition~\ref{prop:residueaverage} now gives
\[
 c_6=c_\alpha-\kappa(1+\log H)
    +\frac1Z\sum_{D_F\le H}\frac1{D_F}\sum_{m\le Z}p_F(m)
    +O_\beta(H^{-c}+H^{-\beta\lambda/2}).
\]
For $m=2^jn$ with $n$ odd and squarefree,
\[
 p_F(m)=2^{-r_2(F)}[z^j]M_{F_2}(z)
                              \prod_{p\mid n}g_F(p),
\]
so the finite sum uses only the signatures and local splitting data
of the cubic fields with $D_F\le H$, including the dyadic type in Table~\ref{tab:M1}.

\subsection{Distribution of cubic resolvent discriminants}
Among the sextic fields counted by $N_6(X)$, let $N_6(X;t)$ count those
with $D_F\le X^{t/2}$, where $F$ is the cubic resolvent in
Proposition~\ref{prop:algebra} and $0<t<1$.

\begin{corollary}\label{cor:loguniform}
For every fixed $0<t<1$,
\[
 N_6(X;t)=tC_6X^{1/2}\log X+c_rX^{1/2}
              +O_t(X^{1/2-\eta_t}),
 \qquad \eta_t=\tfrac12\min\{tc,(1-t)\lambda,3/16\}>0.
\]
Give the set of isomorphism classes of $6T7$-sextic fields with
$D_T\le X$ the uniform measure. As $X\to\infty$, the random variables
\[
 \frac{\log D_F}{\log(X^{1/2})}
\]
converge in distribution to the uniform law on $[0,1]$.
\end{corollary}
\begin{proof}
Put $Y=X^{1/2}$ and $U=Y^t$. Lemma~\ref{lem:smallresolvent} with
$\eta=1-t$ and Proposition~\ref{prop:residueaverage} give
\begin{align*}
 N_6(X;t)&=\sum_{D_F\le U}A_F(Y/D_F)\\
 &=Y\sum_{D_F\le U}\frac{r_F}{D_F}
              +O_t(Y^{1-(1-t)\lambda}+Y^{13/16})\\
 &=\kappa tY\log Y+c_rY+O_t(Y^{1-2\eta_t}).
\end{align*}
As $\kappa=2C_6$, Theorem~\ref{thm:main} gives
$N_6(X;t)/N_6(X)\to t$. The support lies in $[0,1]$ because
$1\le D_F\le D_Ff(K)\le Y$, proving convergence to the uniform law.
\end{proof}

\subsection{Monomial heights}
For $u,v>0$, let $N_{u,v}(X)$ count quartic $S_4$-fields with
$D_F^u f(K)^v\le X$. The fixed-index series $\Lambda(s)$ and the
residue sum $\sum_F r_F D_F^{-s}$ converge absolutely for
$\operatorname{Re}s>1$ by Lemma~\ref{lem:alphasums} and
Proposition~\ref{prop:residueaverage}.

\begin{theorem}\label{thm:threephase}
For fixed $u,v>0$,
\[
 N_{u,v}(X)\sim
 \begin{cases}
   \Lambda(v/u)X^{1/u},&u<v,\\[2pt]
   (\kappa/u)X^{1/u}\log X,&u=v,\\[2pt]
   \displaystyle X^{1/v}\sum_F r_F D_F^{-u/v},&u>v.
 \end{cases}
\]
The three leading constants are positive. If $u=v$, the secondary expansion of
Theorem~\ref{thm:main} holds after substituting $X^{2/u}$ for the
sextic discriminant bound.
\end{theorem}
\begin{proof}
Extend $A_F(x)$ and $C_m(x)$ by zero for $x<1$. If $u=v$, then
$N_{u,u}(X)=N_6(X^{2/u})$, so Theorem~\ref{thm:main} gives both terms.

If $u<v$, put $s=v/u>1$ and $W=X^{1/u}$. Grouping by $m$ gives
$N_{u,v}(X)=\sum_m C_m(Wm^{-s})$. By Proposition~\ref{prop:fixedindex},
\[
 \frac{C_m(Wm^{-s})}{W}\longrightarrow \frac{\alpha(m)}{m^s},
 \qquad \frac{C_m(Wm^{-s})}{W}\ll\frac{\tau_3(m)}{m^s}.
\]
Since $\sum_m\tau_3(m)m^{-s}=\zeta(s)^3$, dominated convergence gives
$N_{u,v}(X)/W\to\Lambda(s)$.

If $u>v$, put $s=u/v>1$ and $W=X^{1/v}$. Grouping by $F$ gives
$N_{u,v}(X)=\sum_F A_F(WD_F^{-s})$, with
$A_F(WD_F^{-s})/W\to r_FD_F^{-s}$ by Proposition~\ref{prop:convexfixed}.
Lemma~\ref{lem:analytic} and Proposition~\ref{prop:convexfixed} with
$\epsilon=1/16$ give, respectively,
\begin{align*}
 A_F(x)/x &\ll h_2(F)\log^2(2D_F) &&(1\le x\le D_F),\\
 |A_F(x)/x-r_F| &\ll h_2(F)(D_F/x)^{3/16} &&(x>D_F).
\end{align*}
Thus $A_F(WD_F^{-s})/W\ll_\epsilon h_2(F)D_F^{-s+\epsilon}$, since
$r_F\ll_\epsilon D_F^\epsilon$. For $0<\epsilon<s-1$ this majorant
is summable by partial summation in \eqref{eq:torsion-mean}, giving
$N_{u,v}(X)/W\to\sum_F r_FD_F^{-s}$.
Positivity follows from $\alpha(1)>0$, $r_F>0$, and $\kappa>0$.
\end{proof}

For $(u,v)=(1,2)$ the height is $D_F f(K)^2=D_K$. The local identities
\[
 (1-2^{-1})S_2(1/4)=\frac{17}{16},\qquad
 (1-p^{-3})(1+q_pp^{-2})=1+p^{-2}-p^{-3}-p^{-4}
 \quad(p>2)
\]
give Bhargava's quartic-field density \cite{Bha05},
\[
 \Lambda(2)=\frac5{24}\prod_p
              (1+p^{-2}-p^{-3}-p^{-4}).
\]


\begin{thebibliography}{99}
\small
\setlength{\itemsep}{1.5pt}
\setlength{\parskip}{0pt}

\bibitem{Mal04}
G. Malle,
\emph{On the distribution of Galois groups, II},
Experiment. Math. \textbf{13} (2004), 129--135.
\href{https://doi.org/10.1080/10586458.2004.10504527}
{doi:10.1080/10586458.2004.10504527}.

\bibitem{ALWW}
B. Alberts, R. J. Lemke Oliver, J. Wang, and M. M. Wood,
\emph{Inductive methods for counting number fields},
J. Reine Angew. Math. \textbf{835} (2026), 3--61.
\href{https://doi.org/10.1515/crelle-2025-0074}{doi:10.1515/crelle-2025-0074}.

\bibitem{SV}
A. Shankar and I. Varma,
\emph{Malle's conjecture for Galois octic fields over $\mathbb Q$},
J. Reine Angew. Math. \textbf{833} (2026), 195--233.
\href{https://doi.org/10.1515/crelle-2026-0012}{doi:10.1515/crelle-2026-0012}.

\bibitem{BBP}
K. Belabas, M. Bhargava, and C. Pomerance,
\emph{Error estimates for the Davenport--Heilbronn theorems},
Duke Math. J. \textbf{153} (2010), 173--210.
\href{https://doi.org/10.1215/00127094-2010-007}{doi:10.1215/00127094-2010-007}; \href{https://math.dartmouth.edu/~carlp/BBPnew23.pdf}{author manuscript}.

\bibitem{Bha04}
M. Bhargava,
\emph{Higher composition laws III: The parametrization of quartic rings},
Ann. of Math. (2) \textbf{159} (2004), 1329--1360.
\href{https://doi.org/10.4007/annals.2004.159.1329}{doi:10.4007/annals.2004.159.1329}.

\bibitem{Bha05}
M. Bhargava,
\emph{The density of discriminants of quartic rings and fields},
Ann. of Math. (2) \textbf{162} (2005), 1031--1063.
\href{https://doi.org/10.4007/annals.2005.162.1031}{doi:10.4007/annals.2005.162.1031}.

\bibitem{BSW}
M. Bhargava, A. Shankar, and X. Wang,
\emph{Geometry-of-numbers methods over global fields I:
Prehomogeneous vector spaces}, arXiv:1512.03035v2 (2026).
\url{https://arxiv.org/abs/1512.03035v2}.

\bibitem{BTT}
M. Bhargava, T. Taniguchi, and F. Thorne,
\emph{Improved error estimates for the Davenport--Heilbronn theorems},
Math. Ann. \textbf{389} (2024), 3471--3512.
\href{https://doi.org/10.1007/s00208-023-02684-w}{doi:10.1007/s00208-023-02684-w}.

\bibitem{BV}
M. Bhargava and I. Varma,
\emph{On the mean number of $2$-torsion elements in the class groups,
narrow class groups, and ideal groups of cubic orders and fields},
Duke Math. J. \textbf{164} (2015), 1911--1933.
\href{https://doi.org/10.1215/00127094-3120636}{doi:10.1215/00127094-3120636}
(\href{https://arxiv.org/abs/1402.5738}{arXiv:1402.5738}).

\bibitem{CT}
H. Cohen and F. Thorne,
\emph{Dirichlet series associated to quartic fields with given cubic
resolvent}, Res. Number Theory \textbf{2} (2016), article 29.
\href{https://doi.org/10.1007/s40993-015-0001-y}{doi:10.1007/s40993-015-0001-y}.

\bibitem{LTZ}
R. J. Lemke Oliver, J. Thorner, and A. Zaman,
\emph{An approximate form of Artin's holomorphy conjecture and
non-vanishing of Artin $L$-functions},
Invent. Math. \textbf{235} (2024), 893--971.
\href{https://doi.org/10.1007/s00222-023-01232-2}{doi:10.1007/s00222-023-01232-2}.

\bibitem{Yang}
T. Yang,
\emph{Local densities of $2$-adic quadratic forms},
J. Number Theory \textbf{108} (2004), 287--345.
\href{https://doi.org/10.1016/j.jnt.2004.05.002}{doi:10.1016/j.jnt.2004.05.002}; \href{https://people.math.wisc.edu/~tonghaiyang/dense2.pdf}{author manuscript}.

\end{thebibliography}
\end{document}